\documentclass[11pt,a4paper]{article}
\usepackage[margin=23.5mm,top=23mm,bottom=22.5mm,headheight=15pt]{geometry}
\usepackage{amsmath,amssymb,amsthm,mathtools}
\usepackage{fancyhdr,xcolor}
\definecolor{ink}{HTML}{163D54}
\definecolor{ref}{HTML}{106458}
\usepackage[hypertexnames=false,colorlinks=true,citecolor=ref,linkcolor=ink,urlcolor=ref]{hyperref}
\hypersetup{pdftitle={The third homology of Alexander quandles},
 pdfauthor={Takefumi Nosaka},
 pdfkeywords={Alexander quandle, integral homology, group cohomology, cup product}}
\renewcommand{\subsectionmark}[1]{}

\newcommand{\lead}[1]{%
  \par\addvspace{.65\baselineskip}%
  \noindent\textbf{#1.}\enspace\ignorespaces}
\newcommand{\Z}{\mathbb Z}
\newcommand{\F}{\mathbb F}
\providecommand{\llbracket}{\mathopen{[\mkern-2.5mu[}}
\providecommand{\rrbracket}{\mathclose{]\mkern-2.5mu]}}
\newcommand{\G}{\Gamma}
\newcommand{\OO}{\mathcal O}
\newcommand{\cel}{C_*^{\mathrm{cell}}(L)}
\newcommand{\incl}{\operatorname{in}}
\newcommand{\cK}{\mathcal K}
\newcommand{\dd}{\partial}
\newcommand{\id}{\mathrm{id}}
\newcommand{\Ext}{\operatorname{Ext}}
\newcommand{\Hom}{\operatorname{Hom}}
\newcommand{\Sym}{\operatorname{Sym}}
\newcommand{\cok}{\operatorname{coker}}
\newcommand{\im}{\operatorname{im}}
\newcommand{\ord}{\operatorname{ord}}
\newcommand{\Alt}{\operatorname{Alt}}
\newcommand{\gen}[1]{\langle #1\rangle}
\newcommand{\BR}{\mathcal{B} R}
\newcommand{\eps}{\varepsilon}
\newcommand{\pair}[2]{\langle #1,#2\rangle}
\newcommand{\eX}{E_X}
\newcommand{\arx}[1]{\href{https://arxiv.org/abs/#1}{arXiv:#1}}
\newtheorem{mainthm}{Theorem}

\newtheorem{theorem}{Theorem}[section]
\newtheorem{corollary}[theorem]{Corollary}
\newtheorem{lemma}[theorem]{Lemma}
\newtheorem{proposition}[theorem]{Proposition}
\theoremstyle{remark}
\newtheorem{example}[theorem]{Example}
\newtheorem{remark}[theorem]{Remark}
\numberwithin{equation}{section}
\allowdisplaybreaks[1]
\begin{document}
\setlength{\jot}{2pt}
\setlength{\abovedisplayskip}{5.5pt plus 2pt minus 2pt}
\setlength{\belowdisplayskip}{5.5pt plus 2pt minus 2pt}
\setlength{\abovedisplayshortskip}{2pt plus 2pt}
\setlength{\belowdisplayshortskip}{5pt plus 2pt minus 2pt}
\thispagestyle{plain}
\begin{center}
{\LARGE\bfseries The third homology of Alexander quandles}
\par\medskip
{\large Takefumi Nosaka}\par\smallskip
{\small\itshape Department of Mathematics, Institute of Science Tokyo, Japan}
\end{center}
\begin{abstract}
We give an integral presentation of the third quandle homology of
every Alexander quandle and construct a universal $3$-cocycle on triples.
Each orbit contributes a copy of the same extension, whose kernel and
class are determined by a single cup square in group cohomology.
For finite connected Alexander quandles, this extension splits at every
prime $p\ge5$, even when $p$ divides the type.
\end{abstract}

\section[Main results]{Introduction and main results}\label{sec:intro}
A \emph{quandle} is a set $X$ with an operation $*$ such that $x*x=x$ and
each right translation $x\mapsto x*y$ is an automorphism. It is \emph{connected}
if the group generated by the right translations acts transitively on $X$.
For an abelian group $A$ and $T\in\operatorname{Aut}(A)$, the
\emph{Alexander quandle} $X=(A,T)$ has $x*y=Tx+(1-T)y$. Its orbits are the
cosets of $(1-T)A$ (Section~\ref{sec:univ}), so $X$ is connected precisely
when $(1-T)A=A$. Write $H_n^Q(X)$ for the $n$th integral quandle homology
group of $X$.

Carter et al.~\cite[Secs.~3--5]{CJKLS} defined quandle homology by
factoring out degenerate rack chains and used cocycles to construct
state-sum invariants of links and knotted surfaces for finite quandles.
In an $X$-colored
broken surface diagram of a closed oriented surface link, the signed
color triples at triple points sum to a $3$-cycle \cite[Sec.~5, Remark 5.3]{CKS}.
Read the colors from bottom to top at the octant from which the
three normals point outward. The sign is positive when the normals
in top-to-bottom order give the ambient orientation.
A $3$-cocycle evaluates on this cycle to the total weight of the coloring.

For invertible $1-T$, Clauwens described the adjoint group
\cite[Theorem 1]{Adj}. The resulting formula
$H_2^Q(X)\cong(\Lambda^2 A)_T$ is stated in \cite[Corollary 4.3]{BIMNP}.
Ishikawa \cite[Theorem 4.1 and Remark 4.1]{Ish} computed $H_2^Q(X)$
for all Alexander quandles, recovering this formula in the invertible case.
For finite $X$ with $r$ orbits, $H_3^Q(X)$ has rank $r(r-1)^2$
\cite[Remark 4.4]{EG}. For the dihedral quandle $R_m=(C_m,-1)$,
$H_3^Q(R_m)\cong C_m$ for odd primes $m$ \cite[Sec.~3]{NP} and
more generally for odd $m$ \cite[Corollary 3.11]{QHI}.

A finite connected Alexander quandle is \emph{regular} if
$\gcd(|A|,\ord(T))=1$. Nosaka \cite[Theorem B and Corollary 6.9]{Loop}
computed $H_n^Q$ in all positive degrees for the tetrahedral quandle on
$\F_4$ (with $T$ of order three) and for regular cyclic Alexander
quandles of order greater than one. For $A=C_{p^r}$ with $p$ prime and $r\ge1$, regularity
means that $\ord(T)>1$ and $\ord(T)\mid p-1$ (so $p$ is odd).

In this paper we focus on the third integral quandle homology of
arbitrary Alexander quandles. The universal coefficient theorem guarantees
a $3$-cocycle with values in $H_3^Q(X)$ inducing the identity on this
group. We use a cup square to construct such a cocycle explicitly.
Put $\OO=A/(1-T)A$ and define
\[
 \G=\Z\ltimes_T (1-T)A,\qquad (m,a)(n,b)=(m+n,T^na+b),\qquad
 m_x=(1,(1-T)x).
\]
Choose $x_i\in i$ for $i\in\OO$, taking $x_0=0$ for the zero coset.
Form $L$ from the classifying space $\mathrm B\G$ by attaching one
$2$-cell for each orbit $i$ along the loop $h_i=m_{x_i}$, even if some
of the $h_i$ coincide. Put $C=H_2(L)$ and $P=C\otimes C$. Since $L$ is simply connected
(Section~\ref{sec:univ}), $H^2(L;C)\cong\Hom(C,C)$. Choose a cellular cocycle
$\widehat c$ representing $\id_C$ and put $c=\widehat c|_{\mathrm B\G}$
and $f=c\smile c$. Write $Z_*(\G)$ for the cycles of the normalized bar complex
$B_*(\G)$. Set
\begin{equation}\label{eq:E}
 E=\frac{Z_3(\G)\oplus P}{\{(\dd w,f(w))\mid w\in B_4(\G)\}},
 \qquad \eX=\bigoplus_{i\in\OO} E .
\end{equation}
Write $\llbracket z,t\rrbracket$ for the class of $(z,t)$ in $E$.
All orbits share the same $\G,C,P,E$. For connected $X$, we drop orbit
indices and write $\eX=E$.

\begin{mainthm}\label{th:A}
For any Alexander quandle $X$, the chain map
$\Theta:C_*^Q(X)\to\eX[3]$ in \eqref{eq:univdata}--\eqref{eq:composition}
induces an isomorphism
\[
 \Theta_*:H_3^Q(X)\xrightarrow{\ \cong\ }\eX.
\]
\end{mainthm}
Here $C_*^Q(X)$ is the quandle chain complex and $M[j]$ denotes $M$ in
degree $j$. For every $3$-cocycle $\alpha$ with trivial coefficients $M$,
there is a unique homomorphism $\chi:\eX\to M$ with $\alpha(z)=\chi(\Theta_3(z))$
on cycles. Varying the section in \eqref{eq:univdata} preserves these values
and may change $[\Theta_3]$ (Remark~\ref{rem:choice}).

Evaluating $f$ on cycles gives the exact sequence
\begin{equation}\label{eq:ext}
 H_4(\G)\xrightarrow{f_*}P\longrightarrow E\longrightarrow H_3(\G)\longrightarrow0 .
\end{equation}
Here $P\to E$ sends $t$ to $\llbracket0,t\rrbracket$ and $E\to H_3(\G)$
sends $\llbracket z,t\rrbracket$ to $[z]$.
Put $\bar P=\cok f_*$. Under the universal coefficient injection into
$H^4(\G;\bar P)$, the class of $0\to\bar P\to E\to H_3(\G)\to0$
maps to the negative of the projected cup square (Corollary~\ref{cor:split}).
For finite $X$, Proposition~\ref{prop:matrix} gives an integer relation
matrix for $E$ and evaluates $\Theta_3$ in these coordinates for suitable $\widehat c$ and $s$.

For finite connected Alexander quandles, we now study the kernel
of $E\to H_3(\G)$ and the splitting of the extension.
By \eqref{eq:pair} and \eqref{eq:Wang}, $C\cong(\Lambda^2 A)_T$.
Write $[a,b]$ for the class of $a\wedge b$ in $C$ and $u\odot v=u\otimes v+v\otimes u$
in $P$. Evaluating $f$ on shuffle products of four $1$-cycles in $A$ gives
$J:\Lambda^4 A\to P$ (Section~\ref{sec:split}), where
\begin{equation}\label{eq:J}
 J(a\wedge b\wedge c'\wedge d)
 =[a,b]\odot[c',d]-[a,c']\odot[b,d]+[a,d]\odot[b,c'].
\end{equation}
As shown in Section~\ref{sec:split}, the natural surjection
$\cok J\to\bar P$ is an isomorphism after localization at any prime $p\ge5$.
\begin{mainthm}\label{th:B}
Let $X=(A,T)$ be finite and connected. For every prime $p\ge5$,
\[
 H_3^Q(X)_{(p)}\cong H_3(\G)_{(p)}\oplus (\cok J)_{(p)} .
\]
If $X$ is regular of odd order, then
\[
 H_3^Q(X)\cong H_3(A)_T\oplus C\oplus\cok J .
\]
\end{mainthm}
Here $p$ may divide the type $\ord(T)$, the common order of the right
translations. In the examples at $2$ and $3$ in Remark~\ref{rem:small},
$f_*=0$, yet the extension induced by \eqref{eq:ext} does not split.
The Wang sequence
\eqref{eq:Wang} in degree three can be nonsplit even at $p\ge5$
(Proposition~\ref{prop:wang}), but splits for elementary abelian $A$
of odd order.
\begin{mainthm}\label{th:C}
Let $X=(V,T)$ be connected with $V$ a finite-dimensional vector space
over $\F_p$ for an odd prime $p$. As abelian groups,
\[
 H_3(\G)\cong(V\otimes V)_T\oplus(\Lambda^3 V)_T.
\]
If $p\ge5$, or if $p=3$ and $3\nmid\ord(T)$, then
\[
 H_3^Q(X)\cong(V\otimes V)_T\oplus(\Lambda^3 V)_T\oplus\cok J .
\]
All tensor and exterior powers here are over $\F_p$.
\end{mainthm}
Proposition~\ref{prop:families} gives two nonregular families of dimension $2r$
with the same type, characteristic polynomial, $H_2^Q$ and $H_3(\G)$.
The ranks of $J$ differ by $\binom r2$, as do the dimensions of $H_3^Q$.
Corollary~\ref{cor:plane} treats all connected quandles of order $p^2$.

Finally, we compare our results with earlier work. For connected $X$,
we have $C\cong H_2^Q(X)$ by \eqref{eq:norm} and \eqref{eq:low}.
Ishikawa's spectral sequence \cite{IsR} has $E^\infty_{3,0}=0$.
If $C=0$, the row $E^2_{*,1}$ vanishes and convergence to $H_2^Q(X)=0$
gives $E^\infty_{0,2}=0$. Hence the differential
$d_3:H_3(\G)\to H_3^Q(X)$ is an isomorphism.

For finite connected Alexander quandles, Nosaka
\cite[Theorems 3.9 and 8.5]{HT} expressed $H_3^Q(X)$ in terms of the
adjoint group after inverting $2\ord(T)$. For regular $X$, it suffices to invert $2$,
and no localization is needed if $|X|$ is also odd.
Theorem~\ref{th:B} also covers primes $p\ge5$ dividing the type.

For Alexander quandles $X$ on $\F_q$ with scalar $T\ne1$, Mochizuki
\cite{Mo} determined the third quandle cohomology $H_Q^3(X;\F_q)$, and
Ishikawa \cite{IsR} computed the third integral quandle homology $H_3^Q(X)$.
Proposition~\ref{prop:weight} treats arbitrary Alexander quandles and
arbitrary trivial coefficients.

\lead{Notation and conventions}
Throughout, homology, tensor products and exterior powers are over
$\Z$ unless otherwise specified. Put $C_n=\Z/n\Z$ and let $\F_q$ be the field
of order $q$. The subscript $(p)$ denotes localization at $p$.
For $T\in\operatorname{Aut}(M)$ with $M$ abelian, write $M_T=M/(T-1)M$
and $M^T=\ker(T-1)$ for coinvariants and invariants. On tensor and
exterior powers $T$ acts diagonally.

\section[The universal class]{Alexander quandles and the universal class}\label{sec:univ}
We first identify the stabilizers and then construct $\widehat c$ on $L$.
Evaluation on $H_2(\G)$ alone need not determine the class $[c]=[\widehat c]|_{\mathrm B\G}$.

The right action $x^{(n,b)}=T^nx+b$ satisfies
\[
 x^{m_y}=x*y,\qquad m_{x^g}=g^{-1}m_xg,\qquad m_0^{-1}m_x=(0,(1-T)x).
\]
Thus the $m_x$ generate $\G$, and their action contains all translations
by $(1-T)A$. Since $x*y-x\in(1-T)A$, the orbits are precisely the cosets.
Connectedness requires only surjectivity of $1-T$, equivalent to
invertibility for finite $A$.

The stabilizer $\G_{x_i}=\gen{h_i}$ is infinite cyclic, as $h_i^n$ is
the unique element fixing $x_i$ with first coordinate $n$. Every $m_x$ is conjugate to some $h_i$, so $L$ is
simply connected. Changing representatives conjugates the attaching
elements and hence preserves the homotopy type under $\mathrm B\G$.

The rack chain group $C_n^R(X)=\Z[X^n]$ in positive degrees has differential
\[
 \dd=\sum_{j=2}^n(-1)^j(d_j^0-d_j^1).
\]
Here $d_j^0$ deletes entry $j$ and $d_j^1$ first acts on earlier entries by
entry $j$ and then deletes it. We set $C_0^R(X)=0$.
Quotienting by tuples with adjacent equal entries gives $C_*^Q(X)$.
The differential preserves the orbit of the first entry. We use
$C_{*,i}^Q(X)$ and $C_{*,i}^R(X)$ for the corresponding summands.
For an abelian group $M$ with trivial action we use cochains $\Hom(-,M)$ with
$\delta b=b\dd$. In particular, $H_Q^n(X;M)=H^n(\Hom(C_*^Q(X),M))$.

For a group $G$ and trivial coefficients $M$, use the normalized bar
complex $B_*(G)\otimes M$ and $C^*(G;M)=\Hom(B_*(G),M)$.
The empty word $[\,]$ generates $B_0(G)=\Z$. A word $[g_1|\cdots|g_n]$
containing $1_G$ is zero. For nondegenerate words of length $n\ge1$,
face $j$ has sign $(-1)^j$ for $0\le j\le n$. The outer faces delete the
first and last letters, respectively, and inner faces multiply adjacent letters. A cellular model for $L$ has chains
\begin{equation}\label{eq:cells}
 \cel=B_*(\G)\oplus\bigoplus_{i\in\OO}\Z e_i,\qquad |e_i|=2,\qquad
 \dd e_i=[h_i].
\end{equation}
All sections of boundary maps below are additive. Since $L$ has one
vertex and $H_1(L)=0$, the boundary in degree two surjects onto the
free abelian group $C_1^{\mathrm{cell}}(L)$. A section $s_L$ gives
\begin{equation}\label{eq:unit}
 \widehat c(a)=[a-s_L\dd a]\in C,\qquad
 f[g|h|k|\ell]=c(g,h)\otimes c(k,\ell).
\end{equation}
For group cochains, we write $b(g_1,\ldots,g_n)$ for $b[g_1|\cdots|g_n]$.
The cocycle $\widehat c$ kills boundaries and induces $\id_C$.
Any coboundary added to $c$ extends over $L$ since the $1$-chains
are unchanged. Replacing $f$ by $f+\delta b$ changes coordinates in
\eqref{eq:E} by $(z,t)\mapsto(z,t+b(z))$.

Abelianizing $\G$ and using the exact sequence of $(L,\mathrm B\G)$ gives
\begin{equation}\label{eq:pair}
 0\to H_2(\G)\to C\to\Z[\OO]\longrightarrow
 H_1(\G)\to0,\qquad H_1(\G)=\Z\oplus\frac{(1-T)A}{(1-T)^2A}.
\end{equation}
The cell indexed by $i$ maps to $(1,(1-T)x_i\bmod (1-T)^2 A)$.
Evaluation of $[c]$ gives the inclusion $H_2(\G)\to C$, which
determines $[c]$ only up to $\Ext^1_\Z(H_1(\G),C)$ by universal
coefficients (Example~\ref{ex:R4}). For connected $X$, $H_1(\G)=\Z$,
so the ambiguity vanishes and $C\cong H_2(\G)$.

\section[Proof of Theorem A]{Proof of Theorem~\ref{th:A}}\label{sec:proof}
We first identify each orbit summand with $E$ and then realize
these isomorphisms simultaneously by a cocycle on triples.

\subsection{The homology presentation and the extension class}\label{sec:pres}
The same cubical chain algebra $R$ describes the rack chains for each orbit. With Clauwens's product \cite[Sec.~2.4, Proposition 3]{Cl},
$R_0=\Z\G$ and $R_n$ has basis $g s_{y_1}\cdots s_{y_n}$ for
$g\in\G$ and $y_j\in X$. We use the graded Leibniz rule and the relations
\[
 s_xg=g s_{x^g},\qquad \dd s_x=m_x-1,\qquad \dd g=0.
\]
Equivariance of $x\mapsto m_x$ makes $\dd$ well defined, and
$H_0(R)=\Z$ since the $m_x$ generate $\G$. Put $u_i=s_{x_i}$.
Then $\dd u_i=h_i-1$ and $u_i h_i=h_i u_i$, so $\dd u_i^2=0$.

For $i\in\OO$, let $\pi_i:R\to S_i=R/(h_i-1)R$ be the quotient map.
Since $\G_{x_i}=\gen{h_i}$, the assignment $g s_{y_1}\cdots s_{y_n}
\mapsto (x_i^g,y_1,\ldots,y_n)$ identifies $(S_i)_n$ with $C_{n+1,i}^R(X)$
equipped with the negative rack differential. For $x\in i$, put $k_x=(0,x-x_i)$. Then
\[
 x_i^{k_x}=x,\qquad k_xm_y=h_i k_{x*y},\qquad u_i k_x=k_xs_x.
\]
The graded section $\sigma_i$ of $\pi_i$ sends $(x,y_1,\ldots,y_n)$
to $k_x s_{y_1}\cdots s_{y_n}$. Its failure to commute with $\dd$
takes values in $(h_i-1)R$. Since $h_i$ has infinite order, left
multiplication by $h_i-1$ is injective. We can thus define
\[
 (h_i-1)\omega_i=\dd\sigma_i-\sigma_i\dd,\qquad j_i=\sigma_i-u_i\omega_i .
\]
Then $\dd\omega_i=-\omega_i\dd$, so $\dd u_i=h_i-1$ gives $\dd j_i=j_i\dd$.

The following formulas on cycles give mutually inverse isomorphisms.
\[
 H_n(R)\oplus H_{n-1}(R)\ \rightleftarrows\ H_n(S_i),\qquad
 (a,b)\longmapsto\pi_i(a+u_i b),\qquad v\longmapsto(j_i v,\omega_i v).
\]
Indeed $\pi_i(u_i\dd t)=-\dd\pi_i(u_i t)$, and $\pi_i(j_i+u_i\omega_i)=\id$.
For the other composite, write $\sigma_i\pi_i(a+u_i b)=a+u_i b+(h_i-1)t$.
The two components are $a+\dd(u_i t)$ and $b+\dd t$.

The chain section of $C_*^R(X)\to C_*^Q(X)$ in \cite[Theorem~4]{LN}
preserves the first entry. Let $N$ denote its restriction to the summand for orbit $i$.
Thus quandle homology is rack homology modulo the classes of degenerate cycles.
Duplicating the first entry amounts to left multiplication by $u_i$
on $S_i$, since $u_i g=g s_{x_i^g}$ and $u_i h_i=h_i u_i$.
In rack degree two this removes $H_0(R)$. In degree three, duplication
sends $\pi_i(a+mu_i)$ to $\pi_i(u_i a+mu_i^2)$ for $a\in Z_1(R)$ and $m\in\Z$, inducing
\[
 H_1(R)\oplus\Z\longrightarrow H_2(R)\oplus H_1(R),\qquad
 ([a],m)\longmapsto(m[u_i^2]_R,[a]).
\]
Each $(x,y,y)$ is a cycle. Removing these terms from any degenerate
$3$-cycle leaves the duplicate of a rack $2$-cycle, since $\dd(x,x,y)=(x*y,x*y)-(x,x)$.
For $x\in i$ and $y\in j$, $(x,y,y)$ is homologous to
$(x_i,x_j,x_j)=\pi_i(u_j^2)$ by the proof of \cite[Lemma~10]{LN}. Thus
\begin{equation}\label{eq:norm}
 H_2(C_{*,i}^Q(X))\cong H_1(R),\qquad
 H_3(C_{*,i}^Q(X))\cong H_2(R)/\gen{[u_j^2]_R\mid j\in\OO}.
\end{equation}

To compare this quotient with $E$, we pass to the reduced bar construction.
The augmentation $\eps:R\to\Z$ sends vertices to $1$ and positive degrees to $0$.
For $I=\ker\eps$, put $\BR=\bigoplus_{p\ge0}(\Sigma I)^{\otimes p}$,
where suspension raises degree by one and negates the differential.
The differential combines internal differentials and adjacent products
(Appendix~\ref{app:bar}). A bar entry consisting of $g\in\G$ alone denotes
$g-1$, whereas $g s_x$ denotes the product in $R$. Thus
$[(g-1)s_x]=[g s_x]-[s_x]$. The bar word $[u_j^2]$ is distinct from the
homology class $[u_j^2]_R$ in \eqref{eq:norm}. Appendix~\ref{app:bar} proves
the next lemma. For a related topological model in the connected case,
see \cite[Theorem 2.1]{Loop}.

\begin{lemma}\label{lem:bar}
Adjoin to $\cel$ a $3$-cycle $z_i$ for each orbit. The group bar
inclusion extends to a quasi-isomorphism
\[
 \cel\oplus\bigoplus_i\Z z_i\longrightarrow\BR,\qquad
 e_i\longmapsto-[u_i],\qquad z_i\longmapsto[u_i^2].
\]
\end{lemma}

To impose the relations in \eqref{eq:norm}, put
\[
 Y=\BR\big/\Bigl(\bigoplus\nolimits_{j\in\OO}\Z [u_j^2]\Bigr),\qquad
 U=\text{span of words of length at most one in }Y .
\]
The length-one part of $U$ is $\Sigma I$ modulo the cycles $[u_j^2]$.
Thus $H_2(U)\cong H_1(R)$ and $H_3(U)\cong H_2(R)/\gen{[u_j^2]_R\mid j\in\OO}$.
Quotienting out the $z_i$ and their images in Lemma~\ref{lem:bar}
gives a quasi-isomorphism $\iota:\cel\hookrightarrow Y$.
Its cokernel is acyclic and degreewise free by the word basis, hence
contractible. Restriction on cochains is therefore surjective with
acyclic kernel, so $\widehat c$ extends to a cocycle $c_Y$ on $Y$.

We now identify the contribution of words of length two.
The length filtration of $Y/U$ is finite in each degree, with successive
quotients $(\Sigma I)^{\otimes p}$ for $p\ge2$. Since $H_0(I)=0$,
the K\"unneth theorem gives zero homology below $2p$ and
$H_1(R)^{\otimes p}$ in degree $2p$. For $p\ge3$ this vanishing includes
degree five, so length two computes $H_*(Y/U)$ through degree four.
The exact sequence of $(Y,U)$ gives
\begin{equation}\label{eq:low}
 H_{\le3}(Y/U)=0,\qquad
 H_1(R)=H_2(U)\xrightarrow{\ \cong\ } H_2(Y)\cong C,\qquad
 H_4(Y/U)\cong H_1(R)^{\otimes2}\cong P .
\end{equation}
The reduced bar diagonal sums over proper cuts of a word. It is a chain
map and vanishes on $[u_j^2]$, so it descends to $Y$. Hence
$f_Y=c_Y\smile c_Y$ vanishes on $U$ and restricts to $f$ on
$C_4^{\mathrm{cell}}(L)=B_4(\G)$. For $a,b\in Z_1(R)$ we have
\[
 \dd[a|b]=[ab]\in U,\qquad f_Y[a|b]=c_Y[a]\otimes c_Y[b].
\]
As $c_Y$ extends $\widehat c$, it induces the isomorphism $H_2(U)\cong C$.
Thus $f_Y$ realizes the isomorphism $H_4(Y/U)\cong P$ in \eqref{eq:low}.

We incorporate the cup square into the differential as follows.
Given a complex $M_*$ and a $P$-valued $4$-cocycle $f'$, form
$\cK(M_*,f')$ by replacing $M_3$ and its adjacent maps by
\begin{equation}\label{eq:K}
 M_4\xrightarrow{w\mapsto(\dd w,f'(w))}M_3\oplus P
       \xrightarrow{(a,t)\mapsto\dd a} M_2.
\end{equation}
The cocycle condition ensures that $\dd^2=0$. Since $f_Y|_U=0$, we have chain maps
\begin{equation}\label{eq:span}
 U\xrightarrow{\,\eta\,}\cK(Y,f_Y)
 \xleftarrow{\,\iota\,}\cK(\cel,f),
\end{equation}
where $\eta$ inserts zero in $P$ and $\iota$ acts identically on $P$.
The map $\iota$ has the same contractible cokernel as before.
The cokernel of $\eta$ is the middle term of
\[
 0\longrightarrow P[3]\longrightarrow\cK(Y/U,f_Y)
 \longrightarrow Y/U\longrightarrow0 .
\]
The connecting map $H_4(Y/U)\to P$ is the isomorphism $(f_Y)_*$.
By \eqref{eq:low} the cokernel has zero homology in degrees two through
four. Both arrows in \eqref{eq:span} therefore induce isomorphisms on
$H_2$ and $H_3$. The right-hand complex has third homology $E$ by
\eqref{eq:E} and \eqref{eq:cells}.

To realize \eqref{eq:norm} on chains, regard $N(\mathbf x)$ as a chain of $S_i$ and set
\begin{equation}\label{eq:phi}
 \Phi_i:C_{*,i}^Q(X)\longrightarrow U,\qquad
 \Phi_i(\mathbf x)=[j_i N(\mathbf x)-\eps(j_i N(\mathbf x))1_R].
\end{equation}
The sign of the differential on $S_i$ cancels the suspension sign,
so $\Phi_i$ is a chain map. The subtraction affects only degree one,
where $\Phi_i(x)=[k_x]$. On rack homology $(j_i)_*$ is the first
projection. Since $N$ splits the quotient and each $[u_j^2]$ vanishes in $U$,
$(\Phi_i)_*$ gives the isomorphisms in \eqref{eq:norm}. We obtain
$\iota_*^{-1}\eta_*(\Phi_i)_*:H_3(C_{*,i}^Q(X))\xrightarrow{\ \cong\ }E$.

For a rack triple with $x\in i$, we will use the identity
\begin{equation}\label{eq:lift}
 j_i(x,y,z)=k_xs_ys_z-u_i(k_{x*y}s_z-k_{x*z}s_{y*z}).
\end{equation}
Indeed, $k_xm_y=h_i k_{x*y}$ and $k_xm_z=h_i k_{x*z}$ give
$\omega_i(x,y,z)=k_{x*y}s_z-k_{x*z}s_{y*z}$.

\begin{corollary}\label{cor:split}
Let $\bar P=P/f_*H_4(\G)$ and let $\bar f$ be the projection of $f$ to $\bar P$.
Under the universal coefficient inclusion
$\Ext^1_\Z(H_3(\G),\bar P)\hookrightarrow H^4(\G;\bar P)$,
the class of $0\to\bar P\to E\to H_3(\G)\to0$ maps to $-[\bar f]$.
In particular, the extension splits if and only if $[\bar f]=0$.
\end{corollary}
\begin{proof}
We represent an extension class by restricting a lift of free generators to
the relations. In the resolution $0\to\im\dd_4\to Z_3(\G)\to H_3(\G)\to0$,
the lift $z\mapsto\llbracket z,0\rrbracket$ sends $\dd w$ to
$\llbracket0,-f(w)\rrbracket$ by \eqref{eq:E}. The universal coefficient
inclusion is induced by precomposition with $\dd_4$, since
$B_3(\G)/Z_3(\G)\cong\im\dd_3$ is free. This gives $-[\bar f]$.
\end{proof}

\subsection{The universal \texorpdfstring{$3$}{3}-cocycle on triples}\label{sec:triples}
To realize the isomorphism of Section~\ref{sec:pres} on triples, we
first project bar $3$-chains onto cycles. Since $\im\dd_3$ is free,
choose a section $s$ of $\dd_3:B_3(\G)\to\im\dd_3$ and put
\begin{equation}\label{eq:univdata}
 \rho(t)=\llbracket0,t\rrbracket,\qquad
 \beta_s(a)=\llbracket a-s\dd a,0\rrbracket
 \quad(t\in P,\ a\in B_3(\G)).
\end{equation}
By \eqref{eq:E}, $\delta\beta_s=-\rho f$, so $(\beta_s,\rho)$ is a cocycle
on $\cK(\cel,f)$. It sends each cycle $(z,t)$ to $\llbracket z,t\rrbracket$,
hence induces $\id_E$ for every $s$.

More generally, let $M$ be an abelian group with trivial action and take
$\beta\in C^3(\G;M)$, $\rho\in\Hom(P,M)$ with $\delta\beta=-\rho f$.
Write $\pair{u}{v}=\rho(u\otimes v)$ for $u,v\in C$. For $x\in i$, put
\[
 t_{x_i}=-\widehat c(e_i),\qquad
 t_x=t_{x_i}+c(h_i,k_x)-c(k_x,m_x).
\]
For $g,a\in\G$ and $x,y,z\in X$, write $w=y*z$ and define
\begin{align*}
 \ell(g,a,x)&=\beta(g,a,m_x)-\pair{c(g,a)}{t_x},\\
 \varphi(g,y,z)&=\ell(g,m_y,z)-\ell(g,m_z,w),\\
 \psi(y,z)&=\ell(h_j,k_y,z)-\ell(h_j,k_w,w)\\[-2pt]
 &\hspace{10mm}+\pair{t_{x_j}}{t_{x_j}+c(h_j,k_w)-t_z-c(k_y,m_z)} .
\end{align*}
Here $j$ denotes the orbit of $y$, the first argument of $\psi$.

\begin{proposition}\label{prop:weight}
The pair $(\beta,\rho)$ defines a normalized quandle $3$-cocycle
\begin{equation}\label{eq:theta}
 \theta(x,y,z)=\varphi(k_x,y,z)-\varphi(k_y,y,z)+\psi(y,z)
              -\psi(x*y,z)+\psi(x*z,y*z).
\end{equation}
For $(\beta_s,\rho)$ as in \eqref{eq:univdata}, let $\incl_i:E\to\eX$
be the inclusion of summand $i$. The rule
\begin{equation}\label{eq:composition}
 \Theta:C_*^Q(X)\to\eX[3],\qquad
 \Theta_3:X^3\to\eX,\quad(x,y,z)\mapsto\incl_i\theta(x,y,z)
 \quad(x\in i)
\end{equation}
defines a chain map by linear extension in degree three and by
$\Theta_n=0$ for $n\ne3$.

For general $M$, choose a pair $(\beta_i,\rho_i)$ for each orbit $i$.
If $x\in i$, use this pair throughout \eqref{eq:theta}, including all three
$\psi$-terms. This gives the isomorphism
\begin{equation}\label{eq:coho}
 H_Q^3(X;M)\cong
 \prod_{i\in\OO}
 \frac{\{(\beta,\rho)\in C^3(\G;M)\oplus\Hom(P,M)\mid
                    \delta\beta=-\rho f\}}
      {\{(\delta\mu,0)\mid\mu\in C^2(\G;M)\}} .
\end{equation}
\end{proposition}
\begin{proof}
The cokernel of $\iota$ in \eqref{eq:span} is contractible and degreewise free.
Hence $(\beta,\rho)$ extends to a cocycle $(b,\rho)$ on $\cK(Y,f_Y)$
with $b|_{B_3(\G)}=\beta$ and $\delta b=-\rho f_Y$.
To compute its pullback $b\Phi_i$ along $\eta\Phi_i$, we normalize $b$ so that
\begin{equation}\label{eq:gauge}
 b[g|s_x]=b[u_j|k_x]=0\qquad(g\in\G,\ x\in j).
\end{equation}
Define a $2$-cochain $\gamma$ on $Y$, zero off the words $[g s_x]$, by
\[
 \gamma[g s_x]=b[g|s_x]-b[k_x|s_x]-b[u_j|k_x].
\]
As $k_{x_j}=1$, $\gamma[u_j]=0$, so $\gamma\iota=0$. Now $u_jk_x=k_xs_x$ gives
$\delta\gamma[g|s_x]=\gamma[s_x]-\gamma[g s_x]=-b[g|s_x]$ and
$\delta\gamma[u_j|k_x]=\gamma[k_xs_x]=-b[u_j|k_x]$.
Replace $b$ by $b+\delta\gamma$.

By Lemma~\ref{lem:bar}, $c_Y[u_j]=-\widehat c(e_j)=t_{x_j}$.
Evaluating $\delta c_Y=0$ on $[g|s_x]$ and $[u_j|k_x]$ now gives
$c_Y[s_x]=t_x$ and $c_Y[g s_x]=t_x+c(g,m_x)$.
The bar differential gives
\[
\begin{aligned}
 \dd[g|a|s_x]&=-[g|a|m_x]-[ga|s_x]+[a|s_x]+[g|a s_x],\\
 \dd[g|s_y s_z]&=[g|\dd(s_y s_z)]-[g s_y s_z]+[s_y s_z].
\end{aligned}
\]
On the two input words $f_Y$ takes the values $c(g,a)\otimes t_x$ and $0$, respectively.
Using $\delta b=-\rho f_Y$, \eqref{eq:gauge} and $s_y m_z=m_zs_{y*z}$ gives
\begin{align}
 b[g|a s_x]&=\ell(g,a,x),\nonumber\\
 b[g s_y s_z]-b[s_y s_z]&=b[g|\dd(s_y s_z)]=\varphi(g,y,z).
 \label{eq:expand}
\end{align}

To evaluate $b[k_y s_y s_z]$, put $w=y*z$ and $r=k_y s_z-k_w s_w$,
where $y\in j$. Since $k_y m_z=h_jk_w=k_w m_w$, we have
$\dd r=k_w-k_y$, so $b[u_j|\dd r]=0$ by \eqref{eq:gauge}.

The relations defining $Y$ affect only words of length one.
In $Y$, $\dd[u_j^2|k_w]=-[u_j^2 k_w]$ since $[u_j^2]=0$.
The only cut has degrees $(3,1)$, so $f_Y[u_j^2|k_w]=0$ and
$b[k_w s_w^2]=b[u_j^2 k_w]=0$.
Since $c_Y[r]=t_z+c(k_y,m_z)-t_{x_j}-c(h_j,k_w)$, applying $b$ to
$\dd[u_j|r]=-[h_j|r]-[u_j|\dd r]+[u_j r]$ gives
\[
 b[k_y s_y s_z]=b[u_j r]
   =b[h_j|r]-\pair{t_{x_j}}{c_Y[r]}=\psi(y,z).
\]

Applying \eqref{eq:expand} at $k_x$ and $k_y$ gives
$b[k_xs_ys_z]=\varphi(k_x,y,z)-\varphi(k_y,y,z)+\psi(y,z)$.
The last two terms of \eqref{eq:lift} give $-\psi(x*y,z)+\psi(x*z,y*z)$
since $u_i k_a=k_a s_a$ for $a\in i$. Hence $b[j_i(x,y,z)]=\theta(x,y,z)$.
Since $\varphi(g,y,y)=\psi(y,y)=0$ by the definition of $t_y$, this vanishes if $x=y$ or $y=z$.
As $N_3$ adds only degenerate terms, $\theta=b\Phi_i$ on summand $i$.
Hence $\Theta_3\dd_4=0$.

Finally, each factor in \eqref{eq:coho} is $H^3(\cK(\cel,f);M)$
by \eqref{eq:K}, since $\dd_3$ takes values in $B_2(\G)$ and kills $P$.
We have computed $\Phi_i^*\eta^*(\iota^*)^{-1}$ on this factor.
In \eqref{eq:span} and \eqref{eq:phi} all chain groups in degrees one
and two are free, even if $P$ has torsion. Write $Z_j,D_j$ for cycles
and boundaries. Since $\dd_3$ splits onto $D_2$, evaluation
$H^3(-;M)\to\Hom(H_3,M)$ is onto. As $\dd_2$ splits onto $D_1$,
the kernel of evaluation is
\[
 \cok\bigl(\Hom(Z_2,M)\to\Hom(D_2,M)\bigr)=\Ext^1_\Z(H_2,M).
\]
By naturality, the comparisons induce isomorphisms on $H^3$ since they do
so on $H_2$ and $H_3$. Taking cochains on the direct sum over orbits gives the product in \eqref{eq:coho}.
\end{proof}

\begin{proof}[Completion of the proof of Theorem~\ref{th:A}]
Take the normalized extension $(b,\rho)$ of \eqref{eq:univdata}.
As $(b,\rho)\iota=(\beta_s,\rho)$ induces $\id_E$, we have
$(b,\rho)_*=\iota_*^{-1}$ on $H_3$. Since $\theta=(b,\rho)\eta\Phi_i$
on summand $i$, \eqref{eq:composition} gives
\[
 \Theta_*=\bigoplus_{i\in\OO}\bigl(\iota_*^{-1}\eta_*(\Phi_i)_*\bigr)
 \colon H_3^Q(X)\xrightarrow{\ \cong\ }\eX .\qedhere
\]
\end{proof}

\begin{remark}\label{rem:choice}
Fix the orbit representatives and $\widehat c$. By Theorem~\ref{th:A},
each choice of $s$ gives a section $\chi\mapsto[\chi\circ\Theta_3]$ of
the evaluation map $H_Q^3(X;M)\to\Hom(\eX,M)$, whose kernel is
$\Ext^1_\Z(H_2^Q(X),M)$. For two choices $s,s'$ in \eqref{eq:univdata},
we have $\beta_{s'}-\beta_s=\nu\dd_3$, with
$\nu(u)=\llbracket(s-s')u,0\rrbracket$ for $u\in\im\dd_3$.
Thus the values on cycles are unchanged. By \eqref{eq:coho}, the two
$E$-valued cocycles on each orbit summand are cohomologous if and only if
$\nu$ extends to a homomorphism $B_2(\G)\to E$.

For connected $X$, varying $s$ realizes every class in $H_Q^3(X;E)$
inducing $\id_E$. Indeed $c(Z_2(\G))=C$ by \eqref{eq:pair}, so
$f(B_4(\G))=P$ by concatenating bar words. Thus $z\mapsto\llbracket z,0\rrbracket$
maps $Z_3(\G)$ onto $E$ by \eqref{eq:E}. A pair inducing $\id_E$ satisfies
$\rho(t)=\llbracket0,t\rrbracket$ and $\beta(z)=\llbracket z,0\rrbracket$
on cycles. Subtracting cycles from lifts of a basis of $\im\dd_3$,
we can therefore arrange $\beta\circ s=0$, whence $\beta=\beta_s$.

For finite connected $X$, the class varies precisely when $C\ne0$.
Indeed $H_2^Q(X)\cong C$ and $E$ surjects onto $(\Lambda^2 A)^T$
of order $|C|$ by \eqref{eq:ext} and \eqref{eq:Wang},
so $C\ne0$ implies $\Ext^1_\Z(C,E)\ne0$.
\end{remark}

\section[Finite calculations]{Computations for finite Alexander quandles}\label{sec:finite}
For finite $X$, a mapping torus gives a finite presentation of $E$
and a formula for $\Theta_3$ in the same coordinates.

\lead{The mapping torus}
Put $\tau=(1,0)$ and identify $a\in(1-T)A$ with $(0,a)$.
Let $T$ act on bar words letter by letter. Use the mapping cone of $T-1$
\begin{equation}\label{eq:cone}
 W_n=B_n((1-T)A)\oplus B_{n-1}((1-T)A),\qquad
 d(x,y)=(\dd x+(T-1)y,-\dd y)
\end{equation}
with zero second summand for $n=0$. Define $\mathcal I:W\to B_*(\G)$
by $\mathcal I(x,y)=x+\mathcal P y$, where
\begin{equation}\label{eq:prism}
 \mathcal P[a_1|\cdots|a_j]=\sum_{\ell=0}^j(-1)^\ell
 [a_1|\cdots|a_\ell|\tau|Ta_{\ell+1}|\cdots|Ta_j].
\end{equation}
For $v=[(n_1,a_1)|\cdots|(n_j,a_j)]$, let $\bar v$ have letters
$T^{n_{\ell+1}+\cdots+n_j}a_\ell$. Write $v^-$ for $v$ without its last letter.
Compute the powers in $\overline{v^-}$ after this deletion, so $\overline{v^-}=[a]$ for $v=[(m,a)|(n,b)]$.

Define operators $\mathcal N_n$ on the horizontal bar complex $B_*((1-T)A)$ by
$\mathcal N_0=0$, $\mathcal N_{n+1}=\mathcal N_n+T^n$ for $n\in\Z$.
For example, $\mathcal N_{-1}=-T^{-1}$ and
$\mathcal N_2[a]=[a]+[Ta]$. Put $\Psi_0=\id$ and
\begin{equation}\label{eq:Psi}
 \Psi(v)=\bigl(\bar v,\,(-1)^{j-1}\mathcal N_{n_j}\overline{v^-}\bigr)
 \quad(j>0).
\end{equation}
Since $\mathcal N_n[\,]=n[\,]$, we have $\Psi[(n,a)]=([a],n[\,])$.
In particular, $\Psi[\tau]=(0,[\,])$.

\begin{lemma}\label{lem:prism}
The maps $\mathcal I,\Psi$ are chain maps with $\Psi\mathcal I=\id$.
There is a computable homotopy $H$ satisfying
$\dd H+H\dd=1-\mathcal I\Psi$ and $\Psi H=0$.
\end{lemma}
\begin{proof}
On homogeneous bar chains, the differential is the alternating sum of vertex
deletions. Tuples with consecutive equal vertices are zero. Write $(n\,;\,b)$ for the vertex
$(n,T^nb)$. Left multiplication by $(m,x)$ acts by
$(n\,;\,b)\mapsto(n+m\,;\,T^{-m}(b+x))$.
For successive vertices $(m_\ell\,;\,b_\ell)$ the bar letters are
\[
 (n_\ell,a_\ell)=(m_\ell-m_{\ell-1},T^{m_\ell}(b_\ell-b_{\ell-1})).
\]
Tensor the cellular chains of the integer line with the homogeneous
bars on $(1-T)A$. Taking $\G$-coinvariants gives \eqref{eq:cone},
as returning the upper endpoint of $0\to1$ to height zero applies $T$
to horizontal differences. The shuffle map on a vertex or a unit edge
times a horizontal tuple gives, respectively, the inclusion of horizontal
bars or the prism \eqref{eq:prism}.

Conversely, apply the Alexander--Whitney map with the horizontal factor first.
Replace each vertical edge by the oriented path between its endpoints
and then switch factors with the graded sign. The path map vanishes on higher
simplices and is a chain map by additivity of paths. The two terms use the full horizontal tuple at height $m_j$ and,
with sign $(-1)^{j-1}$, its prefix through $b_{j-1}$ along the path
from $m_{j-1}$ to $m_j$.
Returning to height zero gives \eqref{eq:Psi}. This is a left inverse
on horizontal bars and on prisms, where only the last shuffle contributes.

On homogeneous bars, put $D=1-\widetilde{\mathcal I}\widetilde\Psi$
using these lifts. Set $K=0$ on vertices and, recursively, put
\[
 K(v)=\operatorname{cone}_{v_0}(D v-K\dd v),\qquad v=(v_0,\ldots,v_j).
\]
The argument of the cone is a cycle by induction, so prepending $v_0$
gives $\dd K+K\dd=D$ equivariantly. On coinvariants take
$H=(1-\mathcal I\Psi)K$, since $1-\mathcal I\Psi$ is idempotent and
$\Psi(1-\mathcal I\Psi)=0$.
\end{proof}

The Wang sequence of \eqref{eq:cone}, over $\Z$ or a field, gives
\begin{equation}\label{eq:Wang}
 0\longrightarrow H_n((1-T)A)_T\longrightarrow H_n(\G)
 \longrightarrow H_{n-1}((1-T)A)^T\longrightarrow0 .
\end{equation}
In degree two it splits integrally. Send a fixed element $b$ to
$[\tau|b]-[b|\tau]$, the cross product with $[\tau]$ on
$\Z\times((1-T)A)^T$. Thus
\[
 H_2(\G)\cong(\Lambda^2((1-T)A))_T\oplus((1-T)A)^T.
\]
For finite $X$ with $r$ orbits, $H_n(\G)$ is finite for $n\ge2$
by \eqref{eq:Wang}. Thus \eqref{eq:pair} gives $\operatorname{rank} C=r-1$,
and \eqref{eq:ext} recovers $\operatorname{rank} H_3^Q(X)=r(r-1)^2$.

\lead{A relation matrix and the value of a triple}
Write $b_i=(1-T)x_i$. Adjoin to $W_2$ one generator $\widehat e_i$
per orbit with $d\widehat e_i=([b_i],[\,])$, obtaining $\widehat W$.
The comparisons extend by
\[
 \Psi(e_i)=\widehat e_i,\qquad
 \mathcal I(\widehat e_i)=e_i+[\tau|b_i].
\]
Indeed $h_i=\tau b_i$ and $\dd[\tau|b_i]=[b_i]-[h_i]+[\tau]$.
Since $\Psi[\tau|b_i]=0$, the identity $\Psi\mathcal I=\id$ persists.
The exact sequences of pairs give inverse homology isomorphisms.

Compute $C=H_2(\widehat W)$ and take the cocycle $c_{\widehat W}$
of \eqref{eq:unit} on $\widehat W$. Write $(\alpha,\lambda)$ for
its restriction to $W_2=B_2((1-T)A)\oplus B_1((1-T)A)$. Take
$\widehat c=\Psi^*c_{\widehat W}$. Then
\begin{equation}\label{eq:cformula}
 c((m,a),(n,b))=\alpha(T^na,b)-\lambda(\mathcal N_n[a]),\qquad
 \widehat c(e_i)=c_{\widehat W}(\widehat e_i).
\end{equation}
Return to $W$, using $H$ only on group bars. Write $F=f\mathcal I=(F_4,F_3)$
on the two summands of $W_4$. Then
\begin{align}
 F_4[a|b|c'|d]&=\alpha(a,b)\otimes\alpha(c',d),\nonumber\\
 F_3[a|b|c']&=\lambda(a)\otimes\alpha(Tb,Tc')
                     +\alpha(a,b)\otimes\lambda(c').\label{eq:F}
\end{align}
Here $\lambda(a)$ means $\lambda([a])$. Only positions two and four
of $\tau$ in the prism contribute, since $c(\tau,g)=0$ and
$c(a,\tau)=-\lambda(a)$.

\begin{proposition}\label{prop:matrix}
Suppose $X$ is finite. Choose integral bases of $W_4$ and of
$\ker(d_3:W_3\to W_2)$. Present $P$ by $\Z^b\xrightarrow{R_P}\Z^a\to P\to0$
and lift $F$ to $\widetilde F:W_4\to\Z^a$. A relation matrix for each
copy of $E$ is
\begin{equation}\label{eq:matrix}
 \begin{pmatrix}
 d_4:W_4\to\ker d_3&0\\
 \widetilde F&R_P
 \end{pmatrix}.
\end{equation}
Write $\llbracket z,t\rrbracket_W$ for the class of a cycle $z\in W_3$
and $t\in P$ in this presentation. Choose a section $s_W$ of $d_3$ on
its image. For a suitable section $s$ in \eqref{eq:univdata}, we can
compute \eqref{eq:theta} in the coordinates of \eqref{eq:matrix} by taking,
for $v\in B_3(\G)$ and $t\in P$,
\begin{equation}\label{eq:finitebeta}
 \beta_s(v)=\llbracket\Psi v-s_W d\Psi v,-f(Hv)\rrbracket_W,\qquad
 \rho(t)=\llbracket0,t\rrbracket_W .
\end{equation}
\end{proposition}
\begin{proof}
Extend $\mathcal I$ by the identity on $P[3]$. Since $F=f\mathcal I$,
this gives a chain map $\cK(W,F)\to\cK(B_*(\G),f)$, a quasi-isomorphism
by Lemma~\ref{lem:prism} on the quotients by $P[3]$ and hence on the
full complexes. Thus \eqref{eq:matrix} presents $E$.

On $\im\dd_3$ take $s=\mathcal I s_W\Psi+H$. The homotopy identity
gives $\dd s=\id$ there and
\[
 v-s\dd v=\mathcal I(\Psi v-s_Wd\Psi v)+\dd Hv .
\]
As $\llbracket\dd Hv,0\rrbracket=\llbracket0,-f(Hv)\rrbracket$ in $E$,
applying $\mathcal I_*^{-1}$ gives \eqref{eq:finitebeta}.
Smith reduction gives the invariant factors, and computing $H$ uses
only faces, prisms and finite paths.
\end{proof}

\lead{Reduction to the orbit of zero}
\begin{corollary}\label{cor:reduce}
Let $X$ be finite with $r=|\OO|$ and let $X_0$ be the subquandle on
$(1-T)A$. The following formula holds if and only if $(1-T)^2A=(1-T)A$.
\[
 H_3^Q(X)\cong
 \left(H_3^Q(X_0)\oplus H_2^Q(X_0)^{\oplus 2(r-1)}
                  \oplus\Z^{(r-1)^2}\right)^{\oplus r}.
\]
\end{corollary}
\begin{proof}
If $(1-T)^2A=(1-T)A$, then $X_0$ is connected with the same $\G$ as $X$.
Each coset $i$ contains a fixed point since $(1-T)i=(1-T)A$.
Choose these as the $x_i$, so all $h_i=\tau$. In \eqref{eq:cells}
the differences $e_i-e_0$ for $i\ne0$ split off $\Z^{r-1}[2]$,
leaving the complex for $X_0$. Using its section in \eqref{eq:unit}
makes $f$ take values in $H_2^Q(X_0)^{\otimes2}$. Expanding $P$ in
\eqref{eq:E} gives the formula.

Otherwise $X_0$ is disconnected, so $H_3^Q(X_0)$ has positive rank
and the right side has rank greater than $r(r-1)^2$.
\end{proof}
If $\ord(T)$ is prime to $|A|$, averaging over $\gen{T}$ gives
$A=A^T\oplus(1-T)A$, so the corollary applies.

\begin{example}\label{ex:R4}
For $R_4=(C_4,-1)$, $(1-T)A=\gen{a}$ with $a=2$ and $(1-T)^2A=0$.
Take $x_0=0,x_1=1$. Write $v_n=[a|\cdots|a]$ with $n$ letters.
The cycles $(v_2,0)-2(\widehat e_1-\widehat e_0)$ and $(0,v_1)$ in $\widehat W$ give
generators $\zeta,b$ of $C=\Z\oplus C_2$, respectively. Indeed
$\dd v_{2j}=2v_{2j-1}$ for $j>0$ and $\dd v_{2j+1}=0$.
We can take $\alpha(a,a)=\zeta$, $\lambda(a)=b$ and zero cell values.
Now $\ker d_3$ has basis $z=(v_3,0)$. The two columns from $W_4$
give relations
\[
 2z+\zeta\otimes \zeta=0,\qquad b\otimes \zeta+\zeta\otimes b=0.
\]
The first relation eliminates $\zeta\otimes\zeta$, leaving $z$ free.
The second identifies the mixed terms, leaving $b\otimes\zeta$ and
$b\otimes b$ of order two. Thus $E\cong\Z\oplus C_2^2$ and
$H_3^Q(R_4)\cong\Z^2\oplus C_2^4$, as in \cite[Table 1]{LN}.

The correction in \eqref{eq:finitebeta} is needed to recover $\beta_s$.
For $v=[a|\tau|a|\tau]$, $\Psi v=0$ and $f(v)=b\otimes b$ since $c(a,\tau)=-b$.
Thus $\Psi\dd v=0$ while $\beta_s(\dd v)=-\rho(b\otimes b)\ne0$ for every $s$.

To see the ambiguity in $[c]$, note that setting $\alpha=0$
while keeping $\lambda$ preserves evaluation on $H_2(\G)$.
This changes $[c]|_{\gen{a}}$ from $\zeta\bmod 2C$ to zero in
$H^2(C_2;C)\cong C/2C$, since $(\delta\mu)(a,a)=2\mu(a)$ for normalized
$\mu$. The resulting cocycle therefore cannot represent the restriction
of the universal class on $L$ and would give $\Z\oplus C_2^4$ per orbit.
\end{example}

\section[Splitting results]{Splitting results and regular Alexander quandles}\label{sec:split}
Throughout this section $X$ is finite and connected.

\lead{A bilinear representative}
Since $1-T$ is invertible, \eqref{eq:pair} and \eqref{eq:Wang}
give $C\cong(\Lambda^2 A)_T$. Take
\begin{equation}\label{eq:q}
 q(a,b)=[a,(1-T)^{-1}b],\qquad c((m,a),(n,b))=q(T^n a,b).
\end{equation}
Give $A$ the right action $a\cdot(n,b)=T^na$ and its tensor powers
the diagonal action. In $u\smile v$, the product of the arguments
of $v$ acts on the value of $u$ from the right. As $\xi(n,a)=a$
satisfies $\xi(gh)=\xi(g)\cdot h+\xi(h)$ and $q$ is $T$-invariant,
$c=q_*(\xi\smile\xi)$ is a cocycle.
Since $[Ta,b]=[a,T^{-1}b]$, we have
$q(b,a)=-[a,(1-T^{-1})^{-1}b]$, so
$(1-T)^{-1}+(1-T^{-1})^{-1}=1$ gives $q(a,b)-q(b,a)=[a,b]$.
Thus $c$ represents the required class on the generators
$[a|b]-[b|a]$ of $H_2(\G)$. Any $T$-invariant biadditive $q$
with this skew part suffices.

Write $\Alt$ for the signed sum of permutations on $A^{\otimes4}$
and $\wedge$ for exterior projection. In $(q\otimes q)\Alt$,
alternating within each pair gives the two skew parts. Exchanging
the pairs then gives the three terms of \eqref{eq:J}. Thus
$(q\otimes q)\Alt=J\circ\wedge$. This also computes $f$ on the
shuffle product of four $1$-cycles in $A$, so
\begin{equation}\label{eq:inc}
 \im J\subseteq f_*H_4(\G).
\end{equation}
For $\pi_J:P\to\cok J$, vanishing of $[\pi_J f]$ gives the reverse
inclusion and the splitting by Corollary~\ref{cor:split}. The same
argument applies on any primary component.

\lead{A shorter formula for the weight}
In \eqref{eq:cformula} take $\alpha=q$, $\lambda=0$ and zero cell value.
By invariance of $q$, \eqref{eq:Psi} and \eqref{eq:F} give
$F=(F_4,0)$ and $f=F\Psi$, so $fH=0$ by Lemma~\ref{lem:prism}.

Put $b(a,y)=q(Ta,(1-T)y)$, so $b(a,y)=[Ta,y]$ for \eqref{eq:q}. Write
\[
 \mathcal T(a,y,z)=\Psi[k_a|m_y|m_z]
  =\bigl([T^2a|T(1-T)y|(1-T)z],[Ta|(1-T)y]\bigr).
\]
Set $w=y*z$ and
$\Delta=\mathcal T(x,y,z)-\mathcal T(x,z,w)-\mathcal T(y,y,z)+\mathcal T(y,z,w)$.
For the section $s=\mathcal I s_W\Psi+H$ on $\im\dd_3$ used in
\eqref{eq:finitebeta}, the universal cocycle in the coordinates
of \eqref{eq:matrix} is
\begin{equation}\label{eq:short}
 \Theta_3(x,y,z)=\llbracket
 \Delta-s_W d\Delta,\ b(x-y,y)\otimes b(z,z)
                   -b(x-y,z)\otimes b(w,w)\rrbracket_W .
\end{equation}
For $g,h\in\G$, we have $\Psi[\tau|g|h]=0$, so $\beta_s[\tau|g|h]=0$
by \eqref{eq:finitebeta}. Since $h_0=\tau$, $c(\tau,g)=0$
and $t_0=0$, we have $\psi=0$. Substitute $t_y=-b(y,y)$ in $\varphi$
and use biadditivity.

\lead{Proof of Theorem~\ref{th:B}}
For the $1$-cochain $\xi_2(g)=\xi(g)^{\otimes2}$ and the flip $\sigma$ on $A^{\otimes2}$, we have
\[
 \delta\xi_2(g,h)=\xi_2(h)-\xi_2(gh)+\xi_2(g)\cdot h
  =-(1+\sigma)(\xi\smile\xi)(g,h).
\]
Permutations commute with the diagonal action. Cupping with the remaining
factors shows that each adjacent transposition negates
$[\xi^{\smile4}]\in H^4(\G;A^{\otimes4})$. Hence
\[
 24[f]=(q\otimes q)_*\Alt_*[\xi^{\smile4}]
       =J_*\wedge_*[\xi^{\smile4}].
\]
Thus $24[\pi_J f]=0$, so the criterion following \eqref{eq:inc} applies
at every $p\ge5$.

For odd $|A|$, we claim that $[\pi_J f]|_A=0$.
On $A$ the coefficient action is trivial. Write $A=\bigoplus_i A_i$ with $A_i$ cyclic.
For $\mathbf i=(i_1,i_2,i_3,i_4)$ and $\sigma\in S_4$ permuting factors,
the components $\omega_{\mathbf i}$ of $[(\xi|_A)^{\smile4}]$ satisfy
$\omega_{\sigma\mathbf i}=\mathrm{sgn}(\sigma)\sigma_*\omega_{\mathbf i}$.
If two indices agree, their transposition acts trivially on that tensor
summand by cyclicity. Thus $2\omega_{\mathbf i}=0$, and odd order gives
$\omega_{\mathbf i}=0$. Otherwise the orbit sum is $\Alt_*\omega_{\mathbf i}$,
which $\pi_J(q\otimes q)$ kills. No division by three is needed.

Now suppose $X$ is regular, of either parity, and put $t=\ord(T)$. The norm
$\mathcal N_t=\sum_{j=0}^{t-1}T^j$ induces an isomorphism
$H_2(A)_T\to H_2(A)^T$, since both composites with the natural
map back are multiplication by $t$, prime to $|A|$.
The map $[z]\mapsto[(0,\mathcal N_t z)]$ lifts this isomorphism
through \eqref{eq:Wang}. Indeed $\mathcal N_t(T-1)=0$ and
$(0,\mathcal N_t\dd w)=d(0,-\mathcal N_t w)$ in \eqref{eq:cone}.
Composing with the inverse norm yields a section. Thus
$H_3(\G)\cong H_3(A)_T\oplus C$.

Suppose in addition that $|A|$ is odd. Write $\pi_J F_4=\delta v$ by the claim.
Since $F_4$ is invariant and $F_3=0$,
$\delta(v\mathcal N_t,0)=t\,\pi_J F$ on $W$.
Thus $[\pi_J f]=0$ as $f=F\Psi$ and $t$ acts invertibly on $\cok J$.
\hfill$\square$

\section[Applications]{Applications to connected Alexander quandles}\label{sec:plane}
Write $k=\F_p$ for a prime $p$. For connected $X$ with $A$ a finite
$p$-group, $H_3(\G)$ and $C\cong(\Lambda^2 A)_T$ are finite $p$-groups
by \eqref{eq:Wang}. So are $P$ and $E$ by \eqref{eq:ext}, and localization at
$p$ leaves these groups unchanged.

\subsection{Elementary abelian groups}
\begin{lemma}\label{lem:rank}
For every finite connected Alexander quandle and every prime $p$,
\begin{equation}\label{eq:rank}
 \dim_k(H_3(\G)/pH_3(\G))=\dim_k H^3(A;k)^T .
\end{equation}
\end{lemma}
\begin{proof}
We have $\dim\Ext^1_\Z(C,k)=\dim\Hom(C,k)=\dim H^2(\G;k)$,
since $C=H_2(\G)$ is finite and $H_1(\G)=\Z$.
Thus $\dim\Hom(H_3(\G),k)=\dim H^3(\G;k)-\dim H^2(\G;k)$
by universal coefficients. By the dual of \eqref{eq:Wang} this difference
is $\dim H^3(A;k)^T$, as $H^1(A;k)_T=0$ by invertibility of $1-T$,
and fixed and coinvariant dimensions agree on $H^2(A;k)$.
\end{proof}

\begin{proof}[Proof of Theorem~\ref{th:C}]
Put $V^*=\Hom_k(V,k)$, and write $\Sym^2V$ for the symmetric square.
We have $H_2(V)=\Lambda^2 V$. Applying the split K\"unneth exact
sequence over $\Z$ successively to the cyclic factors of $V$ gives
$pH_3(V)=0$. For odd $p$,
the exterior and polynomial generators give
\[
 H^3(V;k)=\Lambda^3 V^*\oplus(V^*\otimes V^*),\qquad
 x\otimes y\longmapsto x\smile\beta_p y,
\]
where $\beta_p$ is the Bockstein for $0\to k\to\Z/p^2\to k\to0$.
Bocksteins vanish on integral cycles, as one sees by lifting cochains
to $\Z$ and dividing their coboundaries by $p$. The elements
$\beta_p(x\smile y)=y\smile\beta_p x-x\smile\beta_p y$
span the alternating subspace. This exhausts the
kernel of evaluation, since by universal coefficients the kernel has
dimension $\dim\Ext^1_\Z(\Lambda^2 V,k)=\dim\Lambda^2 V$.
Dualizing the quotient and using $2\in k^\times$ gives
$H_3(V)\cong\Lambda^3 V\oplus\Sym^2 V$ equivariantly.

Both ends of \eqref{eq:Wang} for $n=3$ are killed by $p$.
Their dimensions sum to $\dim(\Lambda^3 V\oplus V^{\otimes2})_T
=\dim H^3(V;k)^T$, since $\dim(\Lambda^2V)^T=\dim(\Lambda^2V)_T$
and $V^{\otimes2}=\Sym^2V\oplus\Lambda^2 V$.
Thus $\log_p |H_3(\G)|=\dim(H_3(\G)/pH_3(\G))$ by Lemma~\ref{lem:rank}.
Hence $pH_3(\G)=0$. The integral sequence \eqref{eq:Wang} in degree three
is therefore a short exact sequence of $k$-vector spaces and splits
noncanonically. The second formula follows from Theorem~\ref{th:B}.
\end{proof}

\begin{example}\label{ex:inversion}
For $T=-1$ on $V=k^d$ with $p$ odd, put $h=\binom d2$.
Then $C=\Lambda^2 V$, and $J$ is injective because distinct exterior
basis elements have disjoint supports in the tensor basis. Thus
$H_3^Q(X)\cong C_p^{\,d^2+h^2-\binom d4}$, giving $C_p^{51}$ for $d=4$.
\end{example}

\subsection{Two families distinguished by \texorpdfstring{$J$}{J}}\label{sec:families}
Assume $p\ge5$ and let $V$ be a finite-dimensional $k$-space.
Let $T\in\operatorname{GL}(V)$ have just the eigenvalues
$\lambda,\lambda^{-1}\in k^\times$ with $\ord(\lambda)>3$.
Only mixed tensors from the generalized eigenspaces contribute to
degree-two coinvariants, and $\Lambda^3 V$ has eigenvalues among
$\lambda^{\pm1},\lambda^{\pm3}$. Hence $\dim H_3(\G)=2\dim C$ by
Theorem~\ref{th:C}.

For a single Jordan block of size at least two at $\lambda$ and a line at $\lambda^{-1}$,
$\dim C=1$ since the mixed block is unipotent and indecomposable.
Also $J=0$ by alternation on the line, so $H_3^Q(X)\cong C_p^3$.

To see the effect of $J$, let $S=k[t]/(t^r)$, $r\ge2$, and put
\[
 T_s(u,v)=\bigl(\lambda(1+t)u,\lambda^{-1}(1+t)^{-s}v\bigr),
 \qquad Y_s=(S\oplus S,T_s),\qquad s=0,1 .
\]
Write $\G(Y_s)=\Z\ltimes_{T_s}(S\oplus S)$. Both quandles are connected
and nonregular, with the same characteristic polynomial and type
$\ord(\lambda)p^{\lceil\log_p r\rceil}$ since $(1+t)^{p^a}=1+t^{p^a}$.
\begin{proposition}\label{prop:families}
For $s=0,1$ we have $H_2^Q(Y_s)\cong C_p^r$ and
$H_3(\G(Y_s))\cong C_p^{2r}$, whereas
\[
 H_3^Q(Y_0)\cong C_p^{\,r^2+2r},\qquad
 H_3^Q(Y_1)\cong C_p^{\,r(r+5)/2}.
\]
\end{proposition}
\begin{proof}
The mixed component identifies $C$ with $S\otimes_k S$ modulo
$tu\otimes v=u\otimes stv$, since $(1+t)^s=1+st$.
Thus $u\otimes v\mapsto u(st)v$ gives an isomorphism to $S$,
with inverse $v\mapsto1\otimes v$. This proves the assertions for
$H_2^Q$ and $H_3(\G(Y_s))$.

Only two entries from each summand can contribute to $J$.
On $(u,0),(0,v),(u',0),(0,v')$ the two surviving terms cancel for $s=0$.
For $s=1$ they give $(uv)\odot(u'v')-(uv')\odot(u'v)$.
These tensors lie in the kernel of multiplication $S\otimes_k S\to S$.
Taking $(u,v,u',v')=(a,1,1,b)$ gives $a\odot b-1\odot(ab)$. Modulo $\im J$, every symmetric
tensor has the form $1\odot b$, which maps to $2b$ under multiplication. Thus $\im J$ is the
kernel of multiplication on symmetric tensors and has dimension
$\binom{r+1}2-r=\binom r2$. Now apply Theorem~\ref{th:C}.
\end{proof}

\subsection{A nonsplit Wang sequence}
Even if the extension induced by \eqref{eq:ext} splits, the Wang sequence may be nonsplit.

\begin{proposition}\label{prop:wang}
Take $p\ge5$, $1\le a<b$, $A=C_{p^a}\oplus C_{p^b}$ and
$T(x,y)=(-x+y,-y)$, reducing $y$ modulo $p^a$ in the first entry.
For $m=\min(2a,b)$,
\[
 H_3(\G)\cong C_{p^m}\oplus C_{p^b},\qquad
 H_3^Q(X)\cong C_{p^a}\oplus C_{p^m}\oplus C_{p^b}.
\]
The sequence \eqref{eq:Wang} in degree three is nonsplit.
\end{proposition}
\begin{proof}
Here $1-T$ is invertible, $\ord(T)=2p^a$, and $T$ fixes $\Lambda^2 A$.
Thus $C\cong\cok J\cong C_{p^a}$. Let $u,v\in H^2(A;\Z)$ correspond to
the characters $x/p^a,y/p^b$ in $\mathbb Q/\Z$. By K\"unneth,
$u^2,uv,v^2$ generate $H^4(A;\Z)$ independently, of orders $p^a,p^a,p^b$.
Put $h=p^{b-a}$. Since $T^*u=-u+hv$ and $T^*v=-v$, a class
$s u^2+t uv+r v^2$ is fixed precisely when
$p^a\mid 2hs$ and $p^b\mid h(hs-t)$, i.e.\ $p^a$ divides both $hs$ and $t$.
Since $A$ is finite, $H^4(A;\Z)\cong\Hom(H_3(A),\mathbb Q/\Z)$ naturally.
The fixed characters give $H_3(A)_T\cong C_{p^{m-a}}\oplus C_{p^b}$, so
$|H_3(\G)|=p^{m+b}$ by \eqref{eq:Wang}.

By the cyclic resolutions, cup product gives
$H^3(A;k)\cong H^1(A;k)\otimes_k\langle\bar u,\bar v\rangle$,
where bars denote reduction. Here $T^*$ acts by one Jordan block at $-1$
on the first factor and by $-I$ on the second since $p\mid h$.
Thus the fixed space has dimension two and $H_3(\G)$ has two cyclic
factors by Lemma~\ref{lem:rank}.

The second projection intertwines $T$ with inversion and induces the last map in
$C_{p^b}\hookrightarrow A\hookrightarrow\G\to\Z\ltimes_{-1}C_{p^b}$,
where the first map includes the second summand. By \eqref{eq:Wang} the
composite induces an isomorphism on $H_3$, since $H_2(C_{p^b})=0$ and
inversion acts trivially on $H_3(C_{p^b})$. Thus $C_{p^b}$ splits off, leaving $C_{p^m}$.
As $a<m\le b$, the quotient $H_2(A)^T=C_{p^a}$ cannot split off.
The formula for $H_3^Q(X)$ follows from Theorem~\ref{th:B}.
\end{proof}

\subsection{Connected quandles of prime-square order}\label{sec:square}
For $A=C_n$ and $T$ multiplication by a unit $t$ with $\gcd(n,t-1)=1$, $C=H_2(A)=0$.
Thus \eqref{eq:ext} and \eqref{eq:Wang} give
\begin{equation}\label{eq:cyclic}
 H_3^Q(X)\cong H_3(C_n)_T\cong C_{\gcd(n,t+1)} .
\end{equation}
Indeed $T$ acts by $t^2$ on $H_3(C_n)$, dually to $T^*$ on the square of a generator of $H^2(C_n;\Z)$.

\begin{corollary}\label{cor:plane}
Let $X$ be a connected quandle of order $p^2$, with $p$ prime.
Then $X$ is an Alexander quandle on $C_{p^2}$ or on $V=\F_p^2$. The first case is
given by \eqref{eq:cyclic}. In the second case,
\[
 H_3^Q(X)\cong
 \begin{cases}
 C_2\oplus C_4 & p=2,\\
 C_3\oplus C_9 & p=3,\ \text{minimal polynomial }(t+1)^2,\\
 C_p^{\,\nu+2\epsilon} & \text{otherwise},
 \end{cases}
\]
where $\nu=\dim(\Sym^2 V)_T$ and $\epsilon$ is $1$ for $\det T=1$
and $0$ otherwise.
\end{corollary}
\begin{proof}
By Gra\~na \cite[Proposition 3.10]{Gr}, $X$ is affine, so it remains to treat
$V=\F_p^2$. Here $\Lambda^3 V=\Lambda^4 V=0$ and $\dim C=\epsilon$.
Whenever the second formula of Theorem~\ref{th:C} applies, we have
$\dim(V^{\otimes2})_T=\nu+\epsilon$ and $\dim\cok J=\epsilon^2=\epsilon$.

If $p=3$ and $3\mid\ord(T)$, then $T$ is not semisimple since its eigenvalues
in $\F_9^\times$ have order dividing $8$. Connectedness forces a single Jordan block at $-1$.
Over $\F_2$ the minimal polynomial is $t^2+t+1$.
Both exceptions occur in \cite[Table 1]{LN}, as $(t+1)^2=t^2-t+1$ over $\F_3$.
\end{proof}

\begin{remark}\label{rem:small}
In both exceptional cases $P=C_p$ and $pH_3(\G)=0$, by
Theorem~\ref{th:C} for $p=3$ and by the norm argument of
Section~\ref{sec:split} and K\"unneth for $p=2$ ($\ord(T)=3$).
Thus $0\ne pE\subseteq\im(P\to E)$, so $P$ maps isomorphically
onto $pE$. Hence $f_*=0$ on $H_4(\G)$, but the extension induced
by \eqref{eq:ext} is nonsplit and $[f]\ne0$ in $H^4(\G;P)$
by Corollary~\ref{cor:split}.
For the tetrahedral quandle, varying $s$ gives exactly
$|\Ext^1_\Z(C_2,E)|=|E/2E|=4$ classes by Remark~\ref{rem:choice}.
\end{remark}

\subsection{Evaluating the universal cocycle}\label{sec:di}
Let $n=2m+1>1$ and $R_n=(C_n,-1)$. Here $C=P=0$ and
$H_3^Q(R_n)\cong E\cong H_3(W)\cong C_n$ by \eqref{eq:cyclic}.
We evaluate \eqref{eq:short} in cyclic coordinates.

For $a\in C_n$ let $\widehat a$ be its lift to $[-m,m]$. The carry
$\kappa(a,b)=(\widehat a+\widehat b-\widehat{a+b})/n$
is a normalized integral $2$-cocycle, odd under simultaneous negation.
Cupping the identity with the pullback of $\kappa$ under multiplication
by $m$ gives the $T$-invariant cocycle $\gamma(a,b,d)=a\kappa(mb,md)$.
Thus $(\gamma,0)$ is a $C_n$-valued cocycle on $W$.

The chain $(\sum_{j\in C_n}[1|j|1],0)$ is a cycle by cancellation and has value
$\sum_j\kappa(mj,m)=m$ by telescoping. Since $m$ is a unit,
$(\gamma,0)$ induces an isomorphism $\chi:H_3(W)\to C_n$.
Subtract multiples of this cycle from lifts of a basis of $\im d_3$
to arrange $(\gamma,0)s_W=0$. Now
$(\gamma,0)\mathcal T(x,y,z)=x\kappa(y,-z)$ since $2m=-1$ in $C_n$.
Thus \eqref{eq:short} gives $\chi\Theta_3=\theta$ on all triples, where
\begin{equation}\label{eq:di}
 \theta(x,y,z)=(x-y)\bigl(\kappa(y,-z)-\kappa(z,y-2z)\bigr)
   =(x-y)\frac{\widehat y+\widehat{2z-y}-2\widehat z}{n},
\end{equation}
with the division performed before reduction modulo $n$.

For $a\in C_n$ set $z(a)=\sum_{i\in C_n}(0,ia,(i+1)a)$.
Its boundary telescopes, since the $i$th summand has boundary
$r_{i+1}-r_i$ for $r_i=(0,ia)+(2ia,(i+1)a)$.
Put $\epsilon_i=(\widehat{(i+1)a}-\widehat{ia}-\widehat a)/n$. By \eqref{eq:di},
\[
 \theta(z(a))=-a\sum_i i(\epsilon_{i+1}-\epsilon_i)=a\sum_i \epsilon_i=-a^2
 \quad\text{in }C_n .
\]
Here $\sum_i\epsilon_i=-\widehat a$ by telescoping. As $\theta(z(1))=-1$,
$[z(1)]$ generates $H_3^Q(R_n)$ and $[z(a)]=a^2[z(1)]$.
For $n=p$ prime and $a\ne0$, reindexing gives $z(a)=\sum_j(0,j,j+a)$.
Mochizuki's cocycle $\theta_{\mathrm{NP}}$ also takes the value $-a^2$ on this cycle
\cite[Proposition~3.1]{NP}.
Since $(u+p)^p\equiv u^p\pmod{p^2}$, replacing each $\widehat t$ in \eqref{eq:di}
by $\widehat t^{\,p}$ gives $\theta_{\mathrm{NP}}$.
With $g(t)=(\widehat t^{\,p}-\widehat t)/p\bmod p$ and $h(x,y)=(x-y)g(y)$, we obtain
\[
 (\theta-\theta_{\mathrm{NP}})(x,y,z)
 =(x-y)\bigl(2g(z)-g(y)-g(2z-y)\bigr)=(\delta h)(x,y,z).
\]

\lead{Acknowledgments}
The author used OpenAI's ChatGPT to modify and simplify proofs,
check calculations, and draft and revise the English manuscript.
The author takes full responsibility for the content of this paper.

\appendix
\section{The bar comparison}\label{app:bar}
\begin{proof}[Proof of Lemma~\ref{lem:bar}]
For $w=[a_1|\cdots|a_p]$ set $b_j=\sum_{\ell\le j}(|a_\ell|+1)$ and
$b_0=0$. In $\BR$ the internal differential on $a_j$ has sign
$(-1)^{b_{j-1}+1}$ and multiplication of $a_j,a_{j+1}$ has sign
$(-1)^{b_j}$. Write $\mathcal F=\BR\otimes R$ and abbreviate $w\otimes r$ to $wr$, omitting $r$ if $r=1$.
In addition to the tensor differential on $\mathcal F$, include the term
\[
 (-1)^{b_{p-1}+1}[a_1|\cdots|a_{p-1}]\,a_p r\qquad(p>0).
\]
A $\Z$-linear contraction of the augmented complex is
$H(wr)=(-1)^{b_p+1}[a_1|\cdots|a_p|r-\varepsilon(r)1]$,
$H_{-1}(1)=[\,]1_R$. In $\dd H+H\dd$ internal terms cancel by
suspension. The last product returns $w(r-\varepsilon(r)1)$,
and the two terms involving $a_p r$ supply $w\varepsilon(r)$
(or the augmentation does for $p=0$).

For $K\le\G$, $\mathcal F$ is a free right $\Z K$-resolution of $\Z$
since $K$ acts freely on the basis of $R$. The inclusion of the right bar resolution
lifts $\id_\Z$, so the comparison theorem gives a $\Z K$-chain homotopy equivalence.
It remains so on coinvariants, giving $B_*(K)\simeq\mathcal F_K$.

For $K=\G$ the projection induced by $\eps$ fixes group bars. We obtain
\begin{equation}\label{eq:last}
 0\longrightarrow\bigoplus_i \mathcal F_{\G_{x_i}}\otimes\Z[1]
 \xrightarrow{\ \mu\ } \mathcal F_\G/B_*(\G)
 \longrightarrow \BR/B_*(\G)\longrightarrow0 ,
\end{equation}
where $\mu_i([\xi]_{\G_{x_i}}\otimes 1)=[\xi u_i]_{\G}\bmod B_*(\G)$.
This is well defined since $h_i u_i=u_i h_i$, and is a chain map since
$\xi(h_i-1)$ vanishes in $\mathcal F_\G$.
The kernel of the surjection in \eqref{eq:last} identifies with
$\ker(\mathcal F_\G\to\BR)$, freely generated by $\G$-orbits of words
with positive-degree coefficient.
Each such generator has the form $[\xi s_y]_\G$ with $y=x_i^g$.
Send it to $[\xi g^{-1}]_{\G_{x_i}}\otimes 1$ in summand $i$.
Replacing $g$ by $hg$ with $h\in\G_{x_i}$ or $(\xi,g)$ by $(\xi k,gk)$
with $k\in\G$ leaves this value unchanged.
Since $s_y=g^{-1}u_i g$, this map on the kernel is inverse to $\mu$.

The middle term is acyclic, so the connecting map identifies relative
homology in degree $n$ with $\bigoplus_i H_{n-2}(\G_{x_i})$.
In $\mathcal F$ we have
\[
 \dd(-[u_i])=[h_i]+[\,]u_i,\qquad
 \dd[u_i^2]=-[\,]u_i^2 .
\]
Thus the two classes map to $[\,]$ and $-[\,]u_i$ in
$\mathcal F_{\G_{x_i}}$. The latter represents $[h_i]$ by the first
identity. These generate $H_0$ and $H_1$ of the infinite cyclic
stabilizer, whose higher homology vanishes. The comparison is a relative quasi-isomorphism and fixes group bars.
\end{proof}

\phantomsection
\end{document}